\documentclass[12pt,twoside]{amsart}
\usepackage{tgtermes}
\usepackage[T1]{fontenc}
\usepackage{textcomp}
\usepackage[utf8]{inputenc}
\usepackage{xcolor}
\usepackage{verbatim}
\usepackage{mathtools}
\usepackage{amstext}
\usepackage{amsthm}
\usepackage{amssymb}
\usepackage[letterpaper]{geometry}
\usepackage{microtype}
\usepackage[pdfusetitle,
 bookmarks=true,bookmarksnumbered=false,bookmarksopen=false,
 breaklinks=false,pdfborder={0 0 1},backref=false,colorlinks=true]
 {hyperref}
\hypersetup{
 linkcolor=blue,citecolor=blue,urlcolor=blue}

\makeatletter
\numberwithin{equation}{section}
\numberwithin{figure}{section}

\@ifundefined{date}{}{\date{}}
\numberwithin{equation}{section}
\author{}

\makeatother

\theoremstyle{plain}
\newtheorem{thm}{\protect\theoremname}
\newtheorem{lem}[thm]{\protect\lemmaname}
\newtheorem{prop}[thm]{\protect\propositionname}
\usepackage[style=alphabetic,backref=true, isbn=false, url=false, doi=false, backend=biber, maxbibnames=99, giveninits=true, date=year]{biblatex}
\providecommand{\lemmaname}{Lemma}
\providecommand{\propositionname}{Proposition}
\providecommand{\theoremname}{Theorem}

\begin{document}
\title{Smooth convergence of the inverse Monge--Ampère flow on Fano manifolds}
\author{Yi Yao}
\address{School of Mathematics, Hunan University, Changsha, Hunan Province,
P.R. China. }
\email{yeeyoe@163.com}
\begin{abstract}
On Fano manifolds, the inverse Monge--Ampère flow is the gradient
flow of Ding functional. When a Fano manifold admits Kähler--Einstein
metrics, we show that the flow converges smoothly to a Kähler--Einstein
potential, without assumptions on holomorphic vector fields. Several
equivalent convergence criteria are also given. Whether or not the
flow converges, we show that the Ricci potentials $\rho_{t}$ are
uniformly bounded above. Our proof is based on a new estimate of the
Laplacian of $\exp\rho_{t}$. 
\end{abstract}

\maketitle
\global\long\def\vphi{\varphi}%
 
\global\long\def\ddb{\mathrm{i}\partial\bar{\partial}}%
 
\global\long\def\Ric{\mathrm{Ric}}%
 
\global\long\def\bra#1{\left(#1\right)}%

\section{Introduction}

Let $(X,\omega_{0})$ be a compact Kähler manifold of complex dimension
$n$, with $\lambda\omega_{0}\in2\pi c_{1}(X)$ for $\lambda\in\{-1,0,1\}$.
A Kähler metric $\omega_{\varphi}=\omega_{0}+\mathrm{i}\partial\bar{\partial}\varphi$
is Kähler--Einstein if it satisfies $\Ric\left(\omega_{\varphi}\right)=\lambda\omega_{\varphi}$.
When $\lambda=0,-1$, Yau's theorem says that it admits a unique solution.
When $\lambda=1$ (Fano case), the existence of KE metrics is equivalent
to the K-polystability of Fano manifold $X$, which is now known as
the Yau--Tian--Donaldson correspondence. 

Besides the Kähler--Ricci flow, there is another flow approach to
the Kähler--Einstein metric problem. In \cite{collins_inverse_2022},
Collins--Hisamoto--Takahashi introduce the inverse Monge--Ampère
(IMA) flow as the gradient flow of the Ding functional. Similar flows
also appear in the works \cites{cao_about_2013}{phong_geometric_2018}{fang_lai_ma_fully_nonlinear_2011}{fang_lai_inverse_sigma_2012}.
When $\lambda=-1$, \cite[Theorem 1.2]{collins_inverse_2022} showed
that the flow converges smoothly to the unique KE metric. When $\lambda=0$,
it is an instance of Cao--Keller's $\Omega$-Kähler flow \cite{cao_about_2013},
and they showed that it converges to the unique Ricci-flat metric.
We focus on the Fano case ($\lambda=1$) and establish smooth convergence
when KE metric exists. 

Suppose $X$ is a Fano manifold with $\omega_{0}\in2\pi c_{1}(X)$.
Let $\rho_{0}$ be the Ricci potential of $\omega_{0}$ satisfying
\[
\mathrm{Ric}(\omega_{0})-\omega_{0}=\mathrm{i}\partial\bar{\partial}\rho_{0},\ \int_{X}e^{\rho_{0}}\omega^{n}_{0}=V\coloneqq\int_{X}\omega^{n}_{0}.
\]
Set $\nu_{0}=V^{-1}e^{\rho_{0}}\omega^{n}_{0}$. The IMA flow evolves
the metric $\omega_{t}=\omega_{0}+\mathrm{i}\partial\bar{\partial}\varphi_{t}$
according to the equation: 
\begin{equation}
\begin{cases}
{\displaystyle \partial_{t}\varphi_{t}=1-\frac{e^{-\varphi_{t}+c(t)}\nu_{0}}{\omega^{n}_{t}/V}\eqqcolon1-e^{\rho_{t}}\,,\ c(t)=-\log\int_{X}e^{-\varphi_{t}}\,\mathrm{d}\nu_{0}}\\
\varphi_{0}=0\,.
\end{cases}\label{eq:IMA flow}
\end{equation}
Note that $\rho_{t}$ is the normalized Ricci potential for $\omega_{t}$.
Short-time existence follows from the general theory of parabolic
equations. The Ding functional $D(\varphi_{t})=c(t)$ and Ricci--Calabi
energy 
\[
R(\varphi_{t})=-\frac{\mathrm{d}}{\mathrm{d}t}D(\vphi_{t})=\int_{X}\left(e^{\rho_{t}}-1\right)^{2}\omega^{n}_{t}/V
\]
is non-increasing along the flow. \cite{collins_inverse_2022} proved
the long-time existence. If $X$ admits a KE potential $\varphi_{\mathrm{KE}}$
and has no nonzero holomorphic vector fields, they showed that $\varphi_{t}$
converges to $\varphi_{\mathrm{KE}}$ in the $d_{1}$-topology and
in every finite $L^{p}$-norm. In the KE case with nonzero holomorphic
vector fields, they showed that $\omega_{t}$ weakly converges to
a KE metric as currents, modulo the action of identity component of
the automorphism group, see \cite[Theorem 1.3]{collins_inverse_2022}.
Klemyatin \cite{klemyatin_inverse_2025} extended the above $d_{1}$-convergence
to the twisted KE metrics setting. 

Chu--Darvas--Liu \cite{chu_inverse_2026} constructed the IMA flow
on klt $\mathbb{Q}$-Fano varieties. Without assumptions on holomorphic
vector fields, they showed that $\varphi_{t}$ converges in $L^{1}$
to a continuous potential if and only if KE metric exists. And in
that case, $\varphi_{t}$ converges to a KE potential in $d_{1}$-topology. 

\subsection*{Smooth convergence}

We establish the smooth convergence without assumptions on holomorphic
vector fields. 
\begin{thm}
\label{thm:convergence}Let $\varphi_{t}$ solve the IMA flow \eqref{eq:IMA flow}
on a Fano manifold $X$. The following statements are equivalent.
\begin{enumerate}
\item $X$ admits a Kähler--Einstein metric.
\item $\sup_{t\geq0}\sup_{X}\varphi_{t}<\infty$.
\item The potentials $\varphi_{t}$ converge smoothly to a Kähler--Einstein
potential, i.e., it converges in $C^{k}(X,\omega_{0})$ for all $k\ge1$. 
\end{enumerate}
\end{thm}

Proposition \ref{prop:criteria} gives more equivalent criteria for
smooth convergence. 

We sketch the key points in the proof. (1) implies (2) uses the evolution
variational inequality for the Ding functional \cite[Proposition 4.10]{collins_inverse_2022}.
The main step is (2) $\Rightarrow$ (3). Set $u_{t}=e^{\rho_{t}}$,
it evolves according to the porous media equation 
\begin{equation}
\partial_{t}u_{t}=u_{t}\Delta_{t}u_{t}+u^{2}_{t}-\left(R(\varphi_{t})+1\right)u_{t}.\label{eq:porous media INTRO}
\end{equation}
Compared with the previous studies, a new observation is Lemma \ref{lem:G lower},
which does not rely on KE condition. It states that there exists a
constant $C>0$ depending on $\omega_{0}$ such that 
\begin{equation}
\Delta_{t}u_{t}+\frac{n}{n+1}u_{t}\geq-Ce^{-t},\ \forall t\ge0.\label{eq:lower Gt INTRO}
\end{equation}
It follows from the parabolic maximal principle once we find the key
quantity. Roughly speaking, \eqref{eq:lower Gt INTRO} allows us to
replace the diffusion term $\Delta_{t}u_{t}$, then reduces the problem
to an ODE analysis. For instance, in \eqref{eq:growth} we apply \eqref{eq:lower Gt INTRO}
to the evolution identity of $g_{t}=\omega^{n}_{t}/\omega^{n}_{0}$.
Combine with $R(\varphi_{t})=O(1/t)$, we obtain a uniform $L^{4/3}$-bound
of $g_{t}$. Then a uniform bound of $\varphi_{t}$ follows immediately
from the Kołodziej estimate. The uniform bound for the eigenvalues
of $\omega_{t}$ follows from the trace estimate as \cite[Proposition 2.6]{collins_inverse_2022}.
Then Evans--Krylov theory and bootstrapping argument yield the higher
regularity bound. It allows us to extract a smoothly converging subsequence.
Finally, the evolution variational inequality ensures that the limiting
KE potentials coincide. Then smooth convergence is obtained. 

\subsection*{Uniform upper bound for Ricci potential}

When $X$ admits no Kähler--Einstein metric, the limiting behavior
of the flow remains not fully understood. For a relatively Ding-unstable
toric Fano manifold with torus-invariant initial data, \cite[§6]{collins_inverse_2022}
identify the $L^{2}$ limit of $e^{\rho_{t}}$ in moment coordinates
with the optimal destabilizer obtained in \cite{yao_mabuchi_2022}.
In this case, we have $\inf_{X}\rho_{t}\to-\infty$. 

In the general case, the geodesic ray asymptotic to the divergent
flow is constructed by Xia \cite{xia_sharp_2021}. Hisamoto \cite{hisamoto_geometric_2023}
used this ray to establish a Ricci version of moment-weight equality.
Klemyatin \cite[Theorem 1.2]{klemyatin_inverse_2025} used the flow
to construct Nadel multiplier ideal sheaves. The geometric behavior
of the evolving metrics remains less understood.

For the normalized Kähler--Ricci flow on Fano manifolds, Perelman's
estimates give a uniform bound for the Ricci potential, scalar curvature,
and the diameter \cite{sesum_tian_scalar_2008}. It is natural to
ask which of them still hold for the IMA flow. We find that \eqref{eq:lower Gt INTRO}
yields a uniform upper bound for the Ricci potential. 
\begin{thm}
\label{thm:upper rho} For IMA flow \eqref{eq:IMA flow}, there is
a constant $C$ depending only on the initial metric such that $\sup_{X}\rho_{t}\leq C$
for all $t\geq0$. 
\end{thm}

Applying Laplacian estimate \eqref{eq:lower Gt INTRO} to the evolution
identity \eqref{eq:porous media INTRO}, we obtain 
\[
\partial_{t}(u^{-1}_{t})\leq Bu^{-1}_{t}-\frac{1}{n+1}
\]
for a constant $B>0$. Then an ODE analysis yields the upper bound. 

\subsection*{AI disclosure }

A uniform lower bound of $\Delta_{t}u_{t}+u_{t}$ is obtained pre\nobreakdash-COVID-19.
The author is not aware of its utility. Then GPT-6.1 Sol improves
it to \eqref{eq:lower Gt INTRO} and offers the strategy to prove
the smooth convergence. The authors have fully reviewed and verified
all content, and take full responsibility for the correctness of all
results and arguments in this article. 

\subsection*{Acknowledgments}

Thanks to Weiyong He for inspiring discussions on IMA flow around
2018. The author is supported by the National Natural Science Foundation
of China (NSFC) with Grant No. 12231006.

\section{Preliminaries}

\subsection{Potentials, measures and functionals}

Let $X$ be a Fano manifold. Fix a smooth background Kahler metric
$\omega_{0}\in2\pi c_{1}(X)$. Set $V=\int_{X}\omega^{n}_{0}$ and
\[
\mathcal{H}_{\omega_{0}}=\left\{ \varphi\in C^{\infty}(X,\mathbb{R}):\ \omega_{\varphi}=\omega_{0}+\mathrm{i}\partial\bar{\partial}\varphi>0\right\} .
\]
For a positive smooth volume form $\Omega$, set $\mathrm{Ric}(\Omega)=-\mathrm{i}\partial\bar{\partial}\log\Omega\in2\pi c_{1}(X)$,
which is the curvature form of the Hermitian metric on $K^{-1}_{X}$
induced by $\Omega$. In particular, the Ricci form of $\varphi\in\mathcal{H}_{\omega_{0}}$
is $\mathrm{Ric}(\omega_{\varphi})=\mathrm{Ric}(\omega^{n}_{\varphi})$.

Let $\rho_{0}$ be the normalized Ricci potential of $\omega_{0}$
which satisfies 
\[
\mathrm{Ric}(\omega_{0})-\omega_{0}=\mathrm{i}\partial\bar{\partial}\rho_{0},\ \int_{X}e^{\rho_{0}}\omega^{n}_{0}=V.
\]
For $\varphi\in\mathcal{H}_{\omega_{0}}$, we define the probability
measures 
\begin{alignat*}{2}
\mu_{0} & =V^{-1}\omega^{n}_{0},\qquad & \mu_{\varphi} & =V^{-1}\omega^{n}_{\varphi},\\
\nu_{0} & =e^{\rho_{0}}\mu_{0},\qquad & \nu_{\varphi} & =\frac{e^{-\varphi}\nu_{0}}{\int_{X}e^{-\varphi}\,\mathrm{d}\nu_{0}}.
\end{alignat*}
Then we have $\mathrm{Ric}(\nu_{\varphi})=\omega_{\varphi}$. The
normalized Ricci potential $\rho(\varphi)$ of $\omega_{\varphi}$
is given by 
\[
e^{\rho(\varphi)}=\frac{\nu_{\varphi}}{\mu_{\varphi}}.
\]
In particular, $\omega_{\varphi}$ is Kähler--Einstein if and only
if $\mu_{\varphi}=\nu_{\varphi}$.

The Monge--Ampère energy is 
\[
E(\varphi)=\frac{1}{(n+1)V}\sum^{n}_{j=0}\int_{X}\varphi\,\omega^{j}_{\varphi}\wedge\omega^{n-j}_{0}.
\]
Its variation satisfies $\frac{\mathrm{d}}{\mathrm{d}s}E(\varphi_{s})=\int_{X}\dot{\varphi}\,\mu_{\varphi}.$ 
The Ding functional is 
\[
D(\varphi)=-E(\varphi)-\log\int_{X}e^{-\varphi}\,\mathrm{d}\nu_{0},
\]
which satisfies 
\[
\frac{\mathrm{d}}{\mathrm{d}s}D(\varphi_{s})=\int_{X}\dot{\varphi}\left(\nu_{\varphi}-\mu_{\varphi}\right)=\int_{X}\dot{\varphi}\left(e^{\rho(\varphi)}-1\right)\mu_{\varphi}.
\]
\cite{collins_inverse_2022,yao_mabuchi_2022} introduce the Ricci--Calabi
functional 
\[
R(\varphi)=\int_{X}(e^{\rho(\varphi)}-1)^{2}\,\mathrm{d}\mu_{\varphi},
\]
which is the squared gradient norm of Ding functional with respect
to Mabuchi's $L^{2}$-metric. The critical points of $R(\varphi)$
are Mabuchi solitons, which are analogous to extremal metrics. 

\subsection{Inverse Monge--Ampère flow}

We recall some facts about IMA flow (\ref{eq:IMA flow}), see \cite{collins_inverse_2022}
for details. 

By \cite[Theorem 1.3]{collins_inverse_2022}, the flow exists smoothly
for all time. Write $\rho_{t}=\rho(\varphi_{t})$ and $u_{t}=e^{\rho_{t}}$,
the main evolution equation is 
\begin{equation}
\dot{\vphi}_{t}=1-u_{t}.\label{eq:main evolving eq}
\end{equation}
Along this flow, we have 
\[
\frac{\mathrm{d}}{\mathrm{d}t}E(\vphi_{t})=\int_{X}(1-u_{t})\,\mu_{\varphi_{t}}=0,\;E(\vphi_{t})=E(\vphi_{0})=0.
\]
Hence 
\begin{align}
D(\varphi_{t}) & =-\log\int_{X}e^{-\varphi_{t}}\,\mathrm{d}\nu_{0},\nonumber \\
\frac{\mathrm{d}}{\mathrm{d}t}D(\vphi_{t}) & =-R(\vphi_{t})=1-\int_{X}u^{2}_{t}\,\mathrm{d}\mu_{t}.\label{eq:D and R}
\end{align}
By \cite[Corollary 2.5]{collins_inverse_2022}, $R(\vphi_{t})$ is
non-increasing. 

Write $\mu_{t}=\mu_{\varphi_{t}}$ and $\nu_{t}=\nu_{\varphi_{t}}$.
Let $g_{t}$ and $h_{t}$ be their densities relative to $\mu_{0}$,
i.e., we have 
\begin{alignat}{2}
\mu_{t}=g_{t}\mu_{0},\quad & g_{t}=\frac{\omega^{n}_{t}}{\omega^{n}_{0}},\label{eq:densities}\\
\nu_{t}=h_{t}\mu_{0},\quad & h_{t}=e^{-\varphi_{t}+\rho_{0}+c(t)},\quad & c(t)=D(\varphi_{t})=-\log\int_{X}e^{-\varphi_{t}}\,\mathrm{d}\nu_{0}.\nonumber 
\end{alignat}
Since $\nu_{t}=u_{t}\mu_{t}$, we have $u_{t}g_{t}=h_{t}$. 

Let $\Delta_{t}f=\mathrm{tr}_{\omega_{t}}(\mathrm{i}\partial\bar{\partial}f)$
be the complex Laplacian with respect to the evolving metric $\omega_{t}$.
(\ref{eq:main evolving eq}) implies 
\[
\partial_{t}\omega_{t}=-\mathrm{i}\partial\bar{\partial}u_{t},\quad\partial_{t}\log g_{t}=-\Delta_{t}u_{t}.
\]
Since $\rho_{t}=\log u_{t}=-\log g_{t}-\varphi_{t}+\rho_{0}+c(t)$,
taking time derivative, we obtain 
\begin{equation}
\begin{aligned}\partial_{t}\rho_{t}\end{aligned}
=\Delta_{t}u_{t}+u_{t}-a(t),\quad a(t)\coloneqq\int_{X}u^{2}_{t}\,\mathrm{d}\mu_{t}=1+R(\varphi_{t}).\label{eq:evol =00005Crho}
\end{equation}
Then $u_{t}$ satisfies 
\begin{equation}
\partial_{t}u_{t}=u_{t}\Delta_{t}u_{t}+u^{2}_{t}-a(t)u_{t}.\label{eq:evol u}
\end{equation}
Note the diffusion term $u_{t}\Delta_{t}u_{t}$ is the same as the
porous media equation of the slow diffusion type. Since $R(\varphi_{t})$
is non-increasing, we have 
\[
1\leq a(t)\leq a(0).
\]

\section{Upper bound for Ricci potential}

The starting point is the following lower bound estimate of Laplacian. 
\begin{lem}
\label{lem:G lower} Let $G_{t}=\Delta_{t}u_{t}+\frac{n}{n+1}u_{t}$
and $C_{G}=\max\{0,-\min_{X}G_{0}\}\ge0$. Then 
\begin{equation}
G_{t}\geq-C_{G}e^{-t},\ \forall t\ge0.\label{eq:lower Gt}
\end{equation}
\end{lem}

\begin{proof}
Let $g_{i\bar{j}}$ be the components of $\omega_{t}$ in local coordinates.
Since $\dot{g}_{l\bar{k}}=\dot{\vphi}_{l\bar{k}}=-u_{l\bar{k}}$,
we have 
\[
\begin{aligned}\partial_{t}(\Delta_{t}u_{t}) & =\partial_{t}\left(g^{i\bar{j}}_{t}u_{i\bar{j}}\right)=\Delta_{t}(\partial_{t}u)-g^{i\bar{k}}_{t}g^{l\bar{j}}_{t}\dot{g}_{l\bar{k}}u_{i\bar{j}}\\
 & =\Delta_{t}(\partial_{t}u)+H_{t},\qquad H_{t}=|\partial\bar{\partial}u_{t}|^{2}_{\omega_{t}}\,.
\end{aligned}
\]
Set $F_{t}=\Delta_{t}u_{t}+u_{t}$. By \eqref{eq:evol u}, $\partial_{t}u_{t}=u_{t}\left(F_{t}-a_{t}\right)$,
hence 
\[
\begin{aligned}\partial_{t}F_{t} & =(\Delta_{t}+1)\bigl(u_{t}(F_{t}-a_{t})\bigr)+H_{t}\\
 & =u_{t}\Delta_{t}F_{t}+2\mathrm{Re}\langle\partial u_{t},\partial F_{t}\rangle_{\omega_{t}}+(\Delta_{t}u_{t}+u_{t})(F_{t}-a_{t})+H_{t}.
\end{aligned}
\]
For a smooth real function $f(t,x)$, we introduce an operator 
\[
\mathcal{P}_{t}f\coloneqq\partial_{t}f-u_{t}\Delta_{t}f-2\mathrm{Re}\langle\partial u_{t},\partial f\rangle_{\omega_{t}},\quad\langle\partial u_{t},\partial f\rangle_{\omega_{t}}=g^{i\bar{j}}_{t}\partial_{i}u\partial_{\bar{j}}f.
\]
Then the above evolution identity of $F_{t}$ is rewritten as 
\[
\begin{aligned}\mathcal{P}_{t}F_{t} & =F_{t}(F_{t}-a_{t})+H_{t}\,.\end{aligned}
\]
On the other hand, 
\begin{align*}
\mathcal{P}_{t}u_{t} & =u_{t}(F_{t}-a_{t})-u_{t}\Delta_{t}u_{t}-2|\partial u_{t}|^{2}_{\omega_{t}}\\
 & =u_{t}(u_{t}-a_{t})-2|\partial u_{t}|^{2}_{\omega_{t}}\,.
\end{align*}
Consider a combination $G_{t}=F_{t}-\frac{1}{n+1}u_{t}$. The above
two identities imply 
\[
\mathcal{P}_{t}G_{t}+a_{t}G_{t}=F^{2}_{t}-\frac{u^{2}_{t}}{n+1}+H_{t}+\frac{2|\partial u_{t}|^{2}_{\omega_{t}}}{n+1}\,.
\]
Apply Cauchy--Schwarz inequality to the eigenvalues of $\partial\bar{\partial}u_{t}$,
we have 
\[
H_{t}\geq\frac{1}{n}(\Delta_{t}u_{t})^{2}=\frac{1}{n}(F_{t}-u_{t})^{2}.
\]
Hence 
\begin{align*}
\mathcal{P}_{t}G_{t}+a_{t}G_{t} & \geq F^{2}_{t}-\frac{u^{2}_{t}}{n+1}+\frac{(F_{t}-u_{t})^{2}}{n}=\frac{n+1}{n}G^{2}_{t}\ge0.
\end{align*}
This is the reason why we choose the coefficient $\frac{1}{n+1}$
in $G_{t}$. 

Put $A(t)=\int^{t}_{0}a(s)\,\mathrm{d}s$. Then 
\[
\mathcal{P}_{t}\bigl(e^{A(t)}G_{t}\bigr)=e^{A(t)}\bigl(\mathcal{P}_{t}G_{t}+a_{t}G_{t}\bigr)\geq0\,.
\]
Now we employ the parabolic minimal principle. For any $\varepsilon>0$,
consider $Z_{\varepsilon}(t,x)=e^{A(t)}G_{t}(x)+\varepsilon t$. We
have $\mathcal{P}_{t}Z_{\varepsilon}\geq\varepsilon$. Take $T>0$,
let $(t_{*},x_{*})$ be a minimum point of $Z_{\varepsilon}$ over
$[0,T]\times X$. If $t_{*}>0$, then at point $(t_{*},x_{*})$ we
have 
\[
\partial_{t}Z_{\varepsilon}\le0,\ \partial_{x}Z_{\varepsilon}=0,\ \Delta_{t_{*}}Z_{\varepsilon}\geq0.
\]
Hence $\mathcal{P}_{t}Z_{\varepsilon}(t_{*},x_{*})\le0$. This contradicts
$\mathcal{P}_{t}Z_{\varepsilon}\geq\varepsilon$, thus $t_{*}=0$.
Over $[0,T]\times X$, we have 
\[
e^{A(t)}G_{t}(x)+\varepsilon t=Z_{\varepsilon}(t,x)\ge Z_{\varepsilon}(0,x_{*})\ge\min_{X}G_{0}\ge-C_{G}\coloneqq\min\left\{ 0,\min_{X}G_{0}\right\} .
\]
Let $\varepsilon\downarrow0$ and $T$ be arbitrary, we obtain $G_{t}(x)\ge-C_{G}e^{-A(t)}\ge-C_{G}e^{-t}$,
since $a(t)\ge1$. 
\end{proof}

\begin{proof}[Proof of Theorem~\ref{thm:upper rho}]
 By \eqref{eq:evol =00005Crho} and Lemma \ref{lem:G lower}, 
\[
\frac{\partial_{t}u_{t}}{u_{t}}=\partial_{t}\rho_{t}=G_{t}+\frac{u_{t}}{n+1}-a(t)\geq\frac{u_{t}}{n+1}-a(t)-C_{G}e^{-t}.
\]
Fix $x\in X$ and set $v(s)=u_{s}(x)^{-1}$ for $s\geq0$. Since $a(s)\leq a(0)$
and $e^{-s}\leq1$, the preceding inequality gives
\[
v'(s)\leq Bv(s)-\frac{1}{n+1},\qquad B=a(0)+C_{G}>0.
\]
Multiplying by $e^{-B(s-t)}$ and integrating over $s\in[t,T]$ gives
\[
e^{-B(T-t)}v(T)-v(t)\leq-\frac{1-e^{-B(T-t)}}{(n+1)B}\,.
\]
Since $v(T)>0$, we obtain 
\[
v(t)\geq\frac{1-e^{-B(T-t)}}{(n+1)B}.
\]
Letting $T\to\infty$ gives $u_{t}(x)\leq(n+1)B$ for all $x\in X$
and $t\geq0$. 
\end{proof}

\section{Proof of smooth convergence}

We prove Theorem \ref{thm:convergence} along this route: 
\[
\exists\text{ KE metrics }\Rightarrow\ \sup_{[0,\infty)\times X}\vphi_{t}<\infty\ \Rightarrow\ \vphi_{t}\text{ converges smoothly to KE.}
\]
First we show the left implication. Choose a smooth Kähler--Einstein
potential $\phi_{\mathrm{KE}}\in\mathcal{H}_{\omega_{0}}$. Geodesic
convexity of Ding functional implies $D(\phi_{\mathrm{KE}})\le D(\varphi_{t})$
for every $t\ge0$. Let $d_{2}$ be the distance function among potentials
induced from Mabuchi's $L^{2}$-metric. The evolution variational
inequality in the proof of \cite[Proposition 4.10]{collins_inverse_2022}
gives, for $0\le s<t$,
\begin{equation}
\tfrac{1}{2}d_{2}(\varphi_{t},\phi_{\mathrm{KE}})^{2}-\tfrac{1}{2}d_{2}(\varphi_{s},\phi_{\mathrm{KE}})^{2}\le\int^{t}_{s}\bigl(D(\phi_{\mathrm{KE}})-D(\varphi_{\tau})\bigr)\,\mathrm{d}\tau\le0\,.\label{eq:ke-comparison}
\end{equation}
Thus $d_{2}(\varphi_{t},\phi_{\mathrm{KE}})$ is non-increasing. In
particular, $d_{2}(\varphi_{t},\phi_{\mathrm{KE}})\le d_{2}(\varphi_{0},\phi_{\mathrm{KE}})$.
By the triangle inequality, $d_{2}(0,\varphi_{t})$ is also bounded.
Use Darvas's estimate \cite[Corollary 5.6]{darvas_mabuchi_2015},
\[
\sup_{X}\varphi_{t}\le Cd_{2}(0,\varphi_{t})+C\le C'.
\]

From now on, we only suppose $\sup_{X}\varphi_{t}\le M_{0}$ for all
$t\ge0$. We will show that $\vphi_{t}$ converges to a Kähler--Einstein
potential in $C^{k}(X,\omega_{0})$-norm for all $k$. 

\subsection{Uniform $L^{2}$ bound of the density $h_{t}$}

Let $\mathcal{E}^{1}(X,\omega_{0})$ be the space of finite Monge--Ampère
energy potentials. By \cite[Section 1.4, (1.3)]{berman_kahlereinstein_2019},
the set 
\[
\mathcal{K}=\left\{ \phi\in\mathcal{E}^{1}(X,\omega_{0}):\ \sup_{X}\phi\leq M_{0},\ E(\phi)\geq-M_{0}\right\} 
\]
is compact with respect to the $L^{1}(\mu_{0})$ topology. It contains
all $\vphi_{t}$ since $E(\vphi_{t})=0$. By \cite[Proposition 1.4]{berman_kahlereinstein_2019},
the map $\phi\mapsto e^{-\phi}$ from $\mathcal{K}$ to $L^{2}(\mu_{0})$
is continuous, so its image is compact. In particular, we have 
\begin{equation}
\sup_{t\geq0}\int_{X}e^{-2\varphi_{t}}\,\mathrm{d}\mu_{0}<\infty\,.\label{eq:int exp vphi bound}
\end{equation}

Next, we bound the $L^{2}$-norm of $h_{t}=e^{-\varphi_{t}+\rho_{0}+c(t)}$.
Recall $c(t)=D(\vphi_{t})$ is decreasing, hence 
\begin{equation}
H_{2}:=\sup_{t\geq0}\|h_{t}\|_{L^{2}(\mu_{0})}\leq e^{\max_{X}\rho_{0}+c(0)}\sup_{t\geq0}\left(\int_{X}e^{-2\varphi_{t}}\,\mathrm{d}\mu_{0}\right)^{1/2}<\infty\,.\label{eq:h}
\end{equation}

\eqref{eq:int exp vphi bound} also gives a lower bound of $D(\vphi_{t})$.
Since $\nu_{0}=e^{\rho_{0}}\mu_{0}$, the Cauchy--Schwarz inequality
gives
\[
\int_{X}e^{-\varphi_{t}}\,\mathrm{d}\nu_{0}\le\|e^{\rho_{0}}\|_{L^{2}(\mu_{0})}\|e^{-\varphi_{t}}\|_{L^{2}(\mu_{0})}\,.
\]
Thus $c(\infty):=\inf_{t\ge0}c(t)$ is finite. The identity \eqref{eq:D and R}
and the monotonicity of $R(\varphi_{t})$ give
\begin{equation}
tR(\varphi_{t})\le\int^{t}_{0}R(\varphi_{s})\,\mathrm{d}s=c(0)-c(t)\le c(0)-c(\infty)\,.\label{eq:diss}
\end{equation}
In particular, $R(\varphi_{t})\to0$ as $t\to\infty$.

\subsection{Uniform bound for the potentials $\protect\vphi_{t}$}

$\ $

\textbf{Step 1}. Linear growth of $\|g_{t}\|_{L^{2}(\mu_{0})}$. Since
$u_{t}g_{t}=h_{t}$, the lower bound \eqref{eq:lower Gt} gives
\begin{equation}
\partial_{t}g_{t}=-g_{t}\Delta_{t}u_{t}=\frac{n}{n+1}h_{t}-g_{t}G_{t}\le h_{t}+C_{G}e^{-t}g_{t}\,.\label{eq:growth}
\end{equation}
Multiplying factor $e^{-C_{G}(1-e^{-t})}$ on both sides, 
\[
\partial_{t}\left(e^{-C_{G}(1-e^{-t})}g_{t}\right)\le e^{-C_{G}(1-e^{-t})}h_{t}\le h_{t}.
\]
Then integrate from $0$ to $t$, with $g_{0}=1$, we obtain 
\begin{equation}
g_{t}\le e^{C_{G}}\left(1+\int^{t}_{0}h_{s}\,\mathrm{d}s\right)\,.\label{eq: bound g by h}
\end{equation}
Apply Cauchy--Schwarz inequality to the time variable, and then integrate
against $\mu_{0}$, 
\[
\left\Vert \int^{t}_{0}h_{s}\,\mathrm{d}s\right\Vert ^{2}_{L^{2}(\mu_{0})}\le t\int^{t}_{0}\|h_{s}\|^{2}_{L^{2}(\mu_{0})}\,\mathrm{d}s\le t^{2}H^{2}_{2}\,.
\]
Apply this bound to \eqref{eq: bound g by h}, we obtain a linear
growth bound: 
\begin{equation}
\|g_{t}\|_{L^{2}(\mu_{0})}\le e^{C_{G}}(1+tH_{2})\,.\label{eq:linear L2 bound of g}
\end{equation}

\textbf{Step 2}. Upgrade \eqref{eq:linear L2 bound of g} to a uniform
bound with the aid of $\sup tR(\varphi_{t})<\infty$. 

Since $g_{t}-h_{t}=(1-u_{t})g_{t}$, consider 
\[
|g_{t}-h_{t}|^{\frac{4}{3}}=\bigl((1-u_{t})^{2}g_{t}\bigr)^{\frac{2}{3}}(g^{2}_{t})^{\frac{1}{3}}.
\]
Apply Hölder's inequality with exponents $3/2$ and $3$ w.r.t. $\mu_{0}$,
note that $\mu_{t}=g_{t}\mu_{0}$, it yields 
\[
\|g_{t}-h_{t}\|_{L^{4/3}(\mu_{0})}\leq\bigl(R(\varphi_{t})\|g_{t}\|_{L^{2}(\mu_{0})}\bigr)^{1/2}.
\]
Since $tR(\varphi_{t})$ is bounded by \eqref{eq:diss}, \eqref{eq:linear L2 bound of g}
gives a uniform bound of $\|g_{t}-h_{t}\|_{L^{4/3}(\mu_{0})}$. By
\eqref{eq:h}, $\|h_{t}\|_{L^{4/3}(\mu_{0})}$ is also uniformly bounded.
Hence so is $\|g_{t}\|_{L^{4/3}(\mu_{0})}$. 

\textbf{Step 3}. Uniform bound of $\varphi_{t}$. The potential $\varphi_{t}$
satisfies 
\[
(\omega_{0}+\mathrm{i}\partial\bar{\partial}\varphi_{t})^{n}=g_{t}\omega^{n}_{0}.
\]
Since $\|g_{t}\|_{L^{4/3}(\mu_{0})}\le C_{g}$, Kołodziej's estimate
\cite{kolodziej_complex_1998} gives $\sup_{X}\varphi_{t}-\inf_{X}\varphi_{t}\leq K$
for a constant $K$ which depends on $\omega_{0}$ and $C_{g}$. Note
that 
\[
\inf_{X}\varphi_{t}\leq E(\varphi_{t})=0\leq\sup_{X}\varphi_{t},
\]
so 
\[
|\varphi_{t}|\leq K,\ \forall t\ge0.
\]
We also obtain a uniform bound for $h_{t}$, 
\begin{equation}
h_{-}\coloneqq e^{-K+\min_{X}\rho_{0}+c(\infty)}\le h_{t}=e^{-\varphi_{t}+\rho_{0}+c(t)}\le e^{K+\max_{X}\rho_{0}+c(0)}\eqqcolon h_{+}.\label{eq:bound h}
\end{equation}

\subsection{Uniform equivalence of evolving metrics}

We derive a uniform bound for the trace. Let $T_{t}=\mathrm{tr}_{\omega_{0}}\omega_{t}$,
$S_{t}=\mathrm{tr}_{\omega_{t}}\omega_{0}$, and $P_{t}=\partial_{t}-u_{t}\Delta_{t}$.
We apply the maximum principle on arbitrary finite closed time intervals
with constants independent of the endpoint.

The calculation in \cite[proof of Proposition 2.6, p. 61]{collins_inverse_2022}
gives 
\[
P_{t}\log T_{t}\le u_{t}(BS_{t}+1),
\]
where $B\ge0$ depends on $\omega_{0}$. Combine with $P_{t}\varphi_{t}=1-u_{t}(n+1-S_{t})$,
we have
\[
P_{t}(\log T_{t}-A\varphi_{t})\le u_{t}(C-S_{t})-A,\ A=B+1,\ C=1+A(n+1).
\]
Over a region $[0,L]\times X$, if $\log T_{t}-A\varphi_{t}$ attains
maximum at $(t_{*},x_{*})$ with $t_{*}>0$, then at this point we
have 
\[
S_{t}\le C,\ u_{t}\ge A/C.
\]
By \eqref{eq:bound h}, $g_{t}=h_{t}/u_{t}\le h_{+}C/A$ at $(t_{*},x_{*})$.
Let $\lambda_{1},\ldots,\lambda_{n}$ be the eigenvalues of $\omega_{t}$
w.r.t. $\omega_{0}$, then 
\[
\sum^{n}_{i=1}\frac{1}{\lambda_{i}}\le C,\ \lambda_{1}\cdots\lambda_{n}\le h_{+}C/A,\ \text{at }(t_{*},x_{*}).
\]
It implies an upper bound for each $\lambda_{i}$, so is for $T_{t}=\sum\lambda_{i}$.
If $t_{*}=0$, $T_{t}(t_{*},x_{*})=n$. Since $|\varphi_{t}|\leq K$
and $(t_{*},x_{*})$ is the maximum point, we obtain a uniform constant
$\Lambda>0$ such that $T_{t}\le\Lambda$ everywhere. 

By Theorem \ref{thm:upper rho}, $u_{t}\le M$ for all time. Thus
$g_{t}=h_{t}/u_{t}\ge h_{-}/M$. Combine with $T_{t}\le\Lambda$,
we obtain a uniform positive lower bound for the eigenvalues of $\omega_{t}$.
Hence there exists $C_{0}>0$, such that 
\[
C^{-1}_{0}\omega_{0}\le\omega_{t}\le C_{0}\,\omega_{0},\ \forall t\ge0.
\]

\subsection{Smooth convergence }

Fix $0<\alpha<1$. On every finite interval $[0,T)$, the potential
bound and the two-sides metric bounds: 
\[
\|\varphi_{t}\|_{C^{0}(X)}\le K,\ C^{-1}_{0}\omega_{0}\le\omega_{t}\le C_{0}\,\omega_{0}
\]
allow us to apply \cite[Proposition 2.7, Corollary 2.8]{collins_inverse_2022},
which is a consequence of parabolic Evans--Krylov theory and Schauder
estimate. For each $k\ge1$, it yields a spatial $C^{k,\alpha}(X,\omega_{0})$
bound for $\varphi_{t}$ which is independent of $T$. Hence we obtain
\[
\sup_{t\ge0}\|\varphi_{t}\|_{C^{k,\alpha}(X,\omega_{0})}\le C_{k,\alpha}\quad(k\ge1)
\]
for a constant $C_{k,\alpha}$ that depends only on $k,\alpha,\omega_{0},K,C_{0}$,
not on $T$. 

Let $t_{j}\to\infty$ be any sequence. Apply the Arzelà--Ascoli theorem
repeatedly and extract the diagonal subsequence, we obtain a subsequence
(still denoted by $t_{j}$) such that $\varphi_{t_{j}}\to\varphi_{\infty}$
in $C^{k}(X,\omega_{0})$ for all $k\ge1$. 

Set $\omega_{\infty}=\omega_{0}+\mathrm{i}\partial\bar{\partial}\varphi_{\infty}$.
The lower metric bound gives $\omega_{\infty}\ge C^{-1}_{0}\omega_{0}$,
so $\omega_{\infty}$ is Kähler. Smooth convergence of $\varphi_{t_{j}}$
implies $c_{\infty}=-\log\int_{X}e^{-\varphi_{\infty}}\,\mathrm{d}\nu_{0}$,
and $g_{t_{j}}\to g_{\infty}\coloneqq\omega^{n}_{\infty}/\omega^{n}_{0}$
smoothly. The formula for $h_{t}$ then gives smooth convergence of
$h_{t_{j}}$ to $h_{\infty}\coloneqq e^{-\varphi_{\infty}+\rho_{0}+c_{\infty}}$.
The uniform positive lower bound for $g_{t_{j}}$ gives smooth convergence
of $u_{t_{j}}=h_{t_{j}}/g_{t_{j}}$ to $u_{\infty}\coloneqq h_{\infty}/g_{\infty}$.
It follows that $\log u_{\infty}$ is the Ricci potential of $\omega_{\infty}$.
Combine these convergence with \eqref{eq:diss}, we obtain 
\[
0=\lim_{j\to\infty}R(\varphi_{t_{j}})=\frac{1}{V}\int_{X}(u_{\infty}-1)^{2}\omega^{n}_{\infty}.
\]
Thus $u_{\infty}\equiv1$, $\varphi_{\infty}$ is a Kähler--Einstein
potential. 

By considering the affine path between potentials, we see that $d_{2}$-distance
can be controlled by $C^{0}$-norm. So we have 
\[
d_{2}(\varphi_{t_{j}},\varphi_{\infty})\le\|\varphi_{t_{j}}-\varphi_{\infty}\|_{C^{0}(X)}\rightarrow0.
\]
Since $\varphi_{\infty}$ is a Kähler--Einstein, \eqref{eq:ke-comparison}
says that $d_{2}(\varphi_{t},\varphi_{\infty})$ is nonincreasing.
Hence we have $d_{2}(\varphi_{t},\varphi_{\infty})\to0$. This ensures
that the limit $\varphi_{\infty}$ is independent of the subsequence
$t_{j}$. 

We have showed that any subsequence admits a further subsequence that
smoothly converges to the same Kähler--Einstein potential. Then the
smooth convergence of $\varphi_{t}$ follows by a contradiction argument.
Proof of Theorem \ref{thm:convergence} is completed. \qed

\subsection{Equivalent criteria for convergence}

In the absence of nonzero holomorphic vector fields, Klemyatin \cite[Theorem 1.1]{klemyatin_inverse_2025}
gave several conditions that are equivalent to $\sup_{[0,\infty)\times X}\vphi_{t}<\infty$.
Use Theorem \ref{thm:convergence}, we remove the vector field assumption,
and add more conditions involving entropy. 

For $1\leq p<\infty$, let $d_{p}$ be the Darvas distance \cite{darvas_mabuchi_2015}
between potentials. For smooth positive probability measures $\mu,\nu$,
set $\mathrm{Ent}(\mu\mid\nu)=\int_{X}\log(\mu/\nu)\,\mathrm{d}\mu$.
Since $E(\varphi_{t})=E(\varphi_{0})=0$, the Aubin--Yau functionals
are 
\[
I(\varphi_{t})=\int_{X}\varphi_{t}(\mathrm{d}\mu_{0}-\mathrm{d}\mu_{t}),\qquad J(\varphi_{t})=\int_{X}\varphi_{t}\,\mathrm{d}\mu_{0}\,.
\]

\begin{prop}
\label{prop:criteria}Along the IMA flow \eqref{eq:IMA flow}, the
following uniform bound conditions are equivalent. All of them are
equivalent to $\varphi_{t}$ converging smoothly to a KE potential. 
\begin{enumerate}
\item \label{cond:uniform-upper}$\sup_{X}\varphi_{t}$ is bounded above.
\item \label{cond:oscillation}Either $\mathrm{osc}_{X}\varphi_{t}$ or
$-\inf_{X}\varphi_{t}$ is bounded above.
\item \label{cond:aubin}Either $I(\varphi_{t})$ or $J(\varphi_{t})$ is
bounded above.
\item \label{cond:distance}For some $1\le p<\infty$, $d_{p}(0,\varphi_{t})$
is bounded.
\item \label{cond:exponential}For some $p>1$, $\int_{X}e^{-p\varphi_{t}}\,\mathrm{d}\mu_{0}$
is bounded.
\item \label{cond:density}Either $\|g_{t}\|_{L^{p}(\mu_{0})}$ or $\|h_{t}\|_{L^{p}(\mu_{0})}$
is bounded for some $p>1$. 
\item \label{cond:entropy}Either $\mathrm{Ent}(\mu_{t}\mid\mu_{0})$ or
$\mathrm{Ent}(\nu_{t}\mid\mu_{0})$ is bounded.
\end{enumerate}
See \eqref{eq:densities} for the definitions of $g_{t},h_{t}$ and
$\mu_{t},\nu_{t}$. 
\end{prop}

\begin{proof}
We first establish the equivalence between \eqref{cond:uniform-upper}--\eqref{cond:distance}.
We show that conditions in \eqref{cond:oscillation}--\eqref{cond:distance}
can imply \eqref{cond:uniform-upper}. By Theorem \ref{thm:convergence},
\eqref{cond:uniform-upper} implies smooth convergence, then all the
remaining conditions follow. 

Since $\inf_{X}\varphi_{t}\le E(\varphi_{t})=0\le\sup_{X}\varphi_{t}$,
the bound of $\mathrm{osc}_{X}\varphi_{t}$ yields the lower bound
of $\inf_{X}\varphi_{t}$. By the formula of $E$, 
\[
0=(n+1)E(\varphi_{t})=J(\varphi_{t})+\frac{1}{V}\sum^{n}_{j=1}\int_{X}\varphi_{t}\,\omega^{j}_{t}\wedge\omega^{n-j}_{0}\geq J(\varphi_{t})+n\inf_{X}\varphi_{t}.
\]
So the lower bound of $\inf_{X}\varphi_{t}$ gives the upper bound
of $J(\varphi_{t})$. Functionals $I$ and $J$ are equivalent to
each other. Use the Green function of $\omega_{0}$, there exists
a constant $C(\omega_{0})$ such that 
\[
\sup_{X}\varphi_{t}\le\int_{X}\varphi_{t}\mathrm{d}\mu_{0}+C(\omega_{0})=J(\varphi_{t})+C(\omega_{0}).
\]
Hence $J(\varphi_{t})\le C'$ implies \eqref{cond:uniform-upper}.
Use inequality $\sup_{X}\varphi_{t}\leq C_{p}\left(1+d_{p}(0,\varphi_{t})\right)$
in \cite[Corollary 4]{darvas_mabuchi_2015}, the upper bound of $d_{p}$-distance
also implies \eqref{cond:uniform-upper}. Now, \eqref{cond:uniform-upper}--\eqref{cond:distance}
are equivalent to each other.

We show the remaining equivalences along this route: 
\begin{align*}
\int_{X}e^{-p\varphi_{t}}\,\mathrm{d}\mu_{0}\ \stackrel{(a)}{\Longrightarrow}\  & \|h_{t}\|_{L^{p}(\mu_{0})}\ \stackrel{(b)}{\Longrightarrow}\ \mathrm{Ent}(\nu_{t}\mid\mu_{0})\ \stackrel{(c)}{\Longrightarrow}\ \sup_{X}\varphi_{t}\\
 & \|g_{t}\|_{L^{p}(\mu_{0})}\ \stackrel{(b)}{\Longrightarrow}\ \mathrm{Ent}(\mu_{t}\mid\mu_{0})\ \stackrel{(c)}{\Longrightarrow}\ \sup_{X}\varphi_{t}
\end{align*}
The uniform bound of $\sup_{X}\varphi_{t}$ implies the others by
Theorem \ref{thm:convergence}. 

Implication $(a)$: by the density formula \eqref{eq:densities} and
$c(t)\downarrow$, 
\[
\int_{X}h^{p}_{t}\,\mathrm{d}\mu_{0}=\int_{X}e^{-p\varphi_{t}+p\rho_{0}+pc(t)}\,\mathrm{d}\mu_{0}\leq e^{p\max_{X}\rho_{0}+pc(0)}\int_{X}e^{-p\varphi_{t}}\,\mathrm{d}\mu_{0}\,.
\]

Implication $(b)$: let $f_{t}=h_{t}$ and $g_{t}$, then $\sigma_{t}=f_{t}\mu_{0}$
is $\nu_{t}$ and $\mu_{t}$ respectively. Use Jensen's inequality
for concave function $\log$ with background measure $\sigma_{t}$,
we have 
\[
\mathrm{Ent}(\sigma_{t}\mid\mu_{0})=\frac{1}{p-1}\int_{X}\log(f^{p-1}_{t})\,\mathrm{d}\sigma_{t}\leq\frac{1}{p-1}\log\int_{X}f^{p}_{t}\,\mathrm{d}\mu_{0}\,.
\]

Implication $(c)$. Set $\psi_{t}=\varphi_{t}-\sup\varphi_{t}$. By
the positivity of alpha-invariant, there exists $\beta,A>0$ such
that $\int_{X}e^{-\beta\psi_{t}}\,\mathrm{d}\mu_{0}\leq A$ for all
$t$. Apply Jensen's inequality with respect to $\sigma_{t}$, 
\[
\log A\geq\log\int_{X}e^{-\beta\psi_{t}}\,\mathrm{d}\mu_{0}=\log\int_{X}e^{-\beta\psi_{t}}f^{-1}_{t}\,\mathrm{d}\sigma_{t}\geq-\beta\int_{X}\psi_{t}\,\mathrm{d}\sigma_{t}-\mathrm{Ent}(\sigma_{t}\mid\mu_{0})\,.
\]
When $f_{t}=g_{t}$, note that 
\[
\int_{X}\psi_{t}\,\mathrm{d}\sigma_{t}=\int\varphi_{t}\,\mathrm{d}\mu_{t}-\sup\varphi_{t}=-(I-J)(\varphi_{t})-\sup\varphi_{t}\le-\sup\varphi_{t}.
\]
It gives $\beta\sup\varphi_{t}\le\mathrm{Ent}(\mu_{t}\mid\mu_{0})+\log A$,
so $(c)$ holds. 

When $f_{t}=h_{t}$, note that 
\[
0\leq\mathrm{Ent}(\nu_{t}\mid\nu_{0})=-\int_{X}\varphi_{t}\,\mathrm{d}\nu_{t}+c(t)\le-\int_{X}\varphi_{t}\,\mathrm{d}\nu_{t}+c(0)\,.
\]
So $\int_{X}\psi_{t}\,\mathrm{d}\sigma_{t}=\int\varphi_{t}\,\mathrm{d}\nu_{t}-\sup\varphi_{t}\le c(0)-\sup\varphi_{t}$.
Put it back, we have 
\[
\beta\sup\varphi_{t}\le\mathrm{Ent}(\nu_{t}\mid\mu_{0})+\beta c(0)+\log A.
\]
Thus $(c)$ holds in the case $f_{t}=h_{t}$. 
\end{proof}

\printbibliography

\end{document}